\documentclass[reqno,11pt]{amsart}
\usepackage{amsmath,amssymb,latexsym,cancel,rotating,hyperref}

\usepackage{eucal}

\usepackage{amscd}
\usepackage[dvips]{color}
\usepackage{multicol}
\usepackage[all]{xy}           
\usepackage{graphicx}
\usepackage{color}
\usepackage{colordvi}
\usepackage{xspace}
\usepackage{tikz}

\usepackage{enumitem}

\numberwithin{equation}{section}

\newtheorem{theorem}{Theorem}[section]

\newtheorem{corollary}[theorem]{Corollary}
\newtheorem{lemma}[theorem]{Lemma}

\newtheorem{definition}[theorem]{Definition}

\input xy
\xyoption{poly}
\xyoption{2cell}
\xyoption{all}

\def\A{\mathcal{A}}

\def\ZZ{\mathbb Z}

\def\e{{\bf{e}}}

\def\ZZ{\mathbb{Z}}

\renewcommand{\eqref}[1]{{\rm (\ref{#1})}}

\begin{document}

\title[On the generalized quantum cluster algebra of type $A^{(2)}_2$]
{On the generalized quantum cluster algebra of type $A^{(2)}_2$ }

\author{Liqian Bai, Ming Ding and Rui Wang}
\address{School of Mathematics and Statistics\\
 Northwestern Polytechnical University\\
  Xi'an, Shaanxi 710072, P.R.China}
\email{bailiqian@nwpu.edu.cn (L.Bai)}
\address{School of Mathematics and Information Science\\
Guangzhou University, Guangzhou 510006, P.R.China}
\email{dingming@gzhu.edu.cn (M.Ding)}
\address{School of Mathematics and Statistics\\
 Northwestern Polytechnical University\\
  Xi'an, Shaanxi 710072, P.R.China} \email{wangrui6@mail.nwpu.edu.cn (R.Wang)}






\maketitle

\begin{abstract}
Let $q$ be a  formal parameter and $\mathcal A_{v}(1,4)$ be a generalized quantum cluster algebra  of type $A_2^{(2)}$ over $\mathbb Z[v^{\pm1}]$, where $v=q^{1/2}$. We define a sequence of  crucial elements $S_n(Z)$
for $n\geq 0$  in $\mathcal A_{v}(1,4)$, where $S_n(x)$ is the Chebyshev polynomial of the second
kind with the initial conditions $S_0(x)=1$ and $S_1(x)=x$. Then we  construct  the  quantum cluster multiplication formulas involving generalized quantum cluster variables and $S_n(Z)$, and further deduce the recursive formulas for the product of arbitrary two generalized quantum cluster variables in $\mathcal A_{v}(1,4)$. As  corollaries,  we  obtain (1) positivity for all generalized quantum cluster variables;   (2) explicit expressions for all generalized quantum cluster variables as  polynomials  in the generalized quantum cluster variables belonging to clusters that are one-step mutations of the initial cluster.
\end{abstract}


\section{Background}
Fomin and Zelevinsky introduced cluster algebras in \cite{ca1,ca2}  to develop a setting for  their study of total positivity \cite{G3} and (dual) canonical bases of quantum groups \cite{G1,G2}.
These algebras have a sequence of generators called cluster variables, which can be computed recursively. Cluster algebras possess natural quantizations developed by Berenstein and Zelevinsky \cite{BZ2005}.
It quickly turned out that cluster theory  relates closely to various branches of mathematics.

Chekhov and Shapiro introduced generalized
cluster algebras in \cite{CS} as a framework for studying the Teichm\"uller theory of Riemann surfaces with orbifold points. Unlike the ordinary cluster algebras, where exchange relations are binomial, the exchange relations in generalized cluster algebras are given by polynomials. Nevertheless, they still exhibit the Laurent phenomenon as cluster algebras, and the general approach to study them is similar to that used for cluster algebras  \cite{nak2, CL1, CL2, BCDX-1, HCXD}. On the quantum side, Bai, Chen, Ding and Xu defined and studied the quantum analogue of generalized cluster algebras, called generalized quantum cluster
algebras  \cite{BCDX,BCDX-2}. Recently, the polynomial property of $F$-polynomials in the setting of generalized quantum cluster algebras was established by Fu, Peng and Ye \cite{fpy}, while Huang and Wang constructed a generalized quantum cluster structure on reduced L$\hat{e}$-Roger-Yang skein algebras of every quasi-triangulable
punctured surface \cite{HW}.

The construction of cluster multiplication formulas is one of the most significant problems in cluster theory, which has attracted widespread interest. The study of cluster multiplication formulas began with Sherman and Zelevinsky, who first derived such formulas for rank two cluster algebras of finite and affine type \cite{SZ}.
 A further breakthrough came from Caldero and Keller, who established multiplication formulas  for simply laced Dynkin quivers \cite{ck}. This result was later extended by Xiao and Xu to  all acyclic types  \cite{XX,X}.
In the quantum setting, Ding and Xu  obtained cluster multiplication formulas for the Kronecker type quantum cluster algebra \cite{dx}, which was later extended to the corresponding generalized quantum cluster algebra \cite{BCDX-3}. Bai, Chen, Ding and Xu subsequently established
explicit cluster multiplication formulas for type $A_2^{(2)}$
\cite{BCDX-4}.
 More recently, Chen, Ding and Zhang constructed cluster multiplication formulas for all acyclic types with arbitrary coefficients, using quotients of derived Hall algebras \cite{cdz}.
However, analogous results remain widely unavailable for generalized quantum cluster algebras.

In this paper, we focus on the generalized quantum cluster algebra of  type $A_2^{(2)}$, which is denoted by $\A_{v}(1,4)$. After collecting the definition of generalized quantum cluster algebras in Section 2, we describe the generalized quantum cluster algebra $\mathcal A_{v}(1,4)$, and  introduce  a class of important elements $S_n(Z)$
 ($n\geq 0$) in Section 3. In Section 4, we  derive cluster multiplication formulas of $\A_{v}(1,4)$, from which one can obtain
 explicit descriptions for all generalized quantum cluster variables as  polynomials in terms of
the variables in clusters which are one-step mutations from the initial
cluster and also the positivity for all generalized quantum cluster variables.
\section{Preliminaries}
We recall some terminology and notation  of generalized quantum cluster algebras in \cite{BCDX,BCDX-2}.

 Let $\widetilde{B}=(b_{ij})$ be an $m\times n$ integer matrix with $m\geq n$ and $\Lambda=(\lambda_{ij})$ a skew-symmetric $m\times m$ integer matrix, which can be identified with a bilinear form satifying
$\lambda_{ij}=\Lambda(e_i,e_j).$
\begin{definition}
A   compatible pair is $(\Lambda,\widetilde{B})$ such that
\[{\widetilde{B}^T}\Lambda  = \left[ {\begin{array}{*{20}{c}}
		D&\bf{0}
\end{array}} \right],\]
where  $D = \text{diag}(\widetilde{d}_1,\widetilde{d}_2, \ldots ,\widetilde{d}_n)$ is a diagonal matrix and  $
\widetilde{d_i}$ is a positive integer for each $1\leq i \leq n.$
\end{definition}

Let $q$ be a  formal parameter, denote by $v=q^{1/2}$ and  $\mathbb{Z}[v^{\pm 1}]$  the ring of integer Laurent polynomials in $v$.
The quantum torus $\mathcal{T}=\mathcal{T}(\Lambda )$ is defined to be the
$\mathbb{Z}[v^{\pm 1}]$-algebra generated by
$\{X(\mathbf{e})|\e\in\mathbb Z^m\}$ satisfying
\begin{equation}
	X(\mathbf{e})X(\mathbf{f})=v^{\Lambda(\e,\bf f)}X(\e+\bf f),
	\qquad \e,\bf f\in\mathbb Z^m.
\end{equation}

 The $\mathbb{Z}$-linear bar-involution of $\mathcal{T}$ is given by
  $$\overline{v^{l}X(\mathbf{e})}=v^{-l}X(\mathbf{e})$$ for all $l\in \ZZ$, $\mathbf{e}\in\ZZ^{m}$.

Denote by $\e_i$  the $i$-th unit vector in $\mathbb{Z}^m$ for all $1\leq i \leq m$ and $X_i$ by $X(\e_i)$,
then
\begin{equation}
	{X_i}{X_j} = {v^{{2\lambda _{ij}}}}{X_j}{X_i}
\end{equation}
for all $1\leq i,j \leq m$.

For each $1\leq i \leq n$, let $d_i$ be a positive integer such that $d_i$ divides $b_{ji}$  and set $\beta_{ji} =\frac{{{b_{ji}}}}{{{d_i}}} $ for all $1\leq j \leq m$. Denote by $\beta^j= \frac{{{1}}}{{{d_j}}}{\bf{b}}_j $ for  $1\leq j \leq n$, where ${\bf{b}}_j$ is  the $j$-th column of $\widetilde{B}$.

Denote by
$$
\mathbf{h}_i=\{h_{i,0}(v),h_{i,1}(v),\ldots,h_{i,d_i}(v)\},  \,\,  1\leq i\leq n,$$
where ${h_{k,l}}({v})\in\ZZ[v^{\pm 1}]$  satisfy that ${h_{k,l}}({v}) = {h_{k,{d_k} - l}}({v})$
and ${h_{k,0}}({v}) = {h_{k,{d_k}}}({v}) = 1$. Set ${\bf{h}} = ({\bf{h}}_1, {\bf{h}}_2, ..., {\bf{h}}_n)$.

\begin{definition}\label{generalized seed}
With the above notations, a generalized quantum seed is  the quadruple $\big(\widetilde{\mathbf{X}},{\bf{h}},\Lambda,\widetilde{B}\big)$, where
 $\widetilde{\mathbf{X}}=\{X_{1},X_2,\ldots, X_{m}\}$ is the extended cluster, which contains the cluster $\mathbf{X}=\{X_{1},X_2,\ldots, X_{n}\}$.
The elements  $X_i$ with indices $1\leq i \leq n$ are called  generalized quantum cluster variables, whereas those with indices $n+1\leq i \leq m$ are called frozen variables.
\end{definition}

For an integer vector ${\bf{a}}=(a_1, a_2, \dots, a_m)\in \mathbb{Z}^m$,  denote by
${[\bf{a}]_{+}}=([a_1]_{+}, [a_2]_{+}, \dots, [a_m]_{+}), $ where $[a]_{+}: = max(a, 0)$ for any integer $a$.

\begin{definition}
For each $1\leq k \leq n$, the mutation of~a  generalized quantum seed $\big(\widetilde{\mathbf{X}},{\bf{h}},\Lambda,\widetilde{B}\big)$ in  direction $k$ is the new generalized quantum seed \smash{$\mu_k\big(\widetilde{\mathbf{X}},{\bf{h}},\Lambda,\widetilde{B}\big):=\big(\widetilde{\mathbf{X}}',{\bf{h}}',
\Lambda',\widetilde{B}'\big)$} given by the following rule
\begin{enumerate}\itemsep=0pt
\item[(1)] the new extended cluster $\widetilde{\mathbf{X}}':=(\widetilde{\mathbf{X}}- \{X_k\})\cup\{X'_{k}\}$ with
\begin{equation}\label{(er)}
{X'_k} = {\mu _k}({X_k}) = \sum\limits_{r = 0}^{{d_k}} {{h_{k,r}}({v})X(r{{\left[ {{\beta ^k}} \right]}_ + } + ({d_k} - r){{\left[ { - {\beta ^k}} \right]}_ + } - {\e_k})} ;
\end{equation}
\item[(2)]
the set ${\bf{h}}': = {\mu _k}({\bf{h}}) = \bf{h};$
\item[(3)]
the skew-symmetric matrix $\Lambda':=\mu_k\big(\Lambda\big)$ with
\begin{gather}\label{(A)}
	\lambda'_{ij}=
	\begin{cases}
		\lambda_{ij}, &\text{ if } i,j\ne k;
		\\
		- {\lambda _{ij}} + \sum\limits_{t = 1}^m {{{[{b_{ti}}]}_ + }{\lambda _{tj}}} , &\text{ if } i= k, j\ne k;
	\end{cases}
\end{gather}
\item[(4)]
the matrix $\widetilde{B}':=\mu_k\big(\widetilde{B}\big)$ with
\begin{gather}\label{(B)}
	b'_{ij}=
	\begin{cases}
		-b_{ij}, &\text{ if }  i=k \text{ or } j=k;
		\\
		b_{ij}+\displaystyle\frac{|b_{ik}|b_{kj}+b_{ik}|b_{kj}|}{2}, &\text{otherwise}.
	\end{cases}
\end{gather}
\end{enumerate}
\end{definition}

Denote by
$\mathop{\mathbb{ZP}}=\mathbb{Z}[v^{ \pm 1}][X^{\pm 1}_{n+1},\ldots,X^{\pm 1}_m]$ and $\mathcal{F}$ the ambient skew-field of fractions
 of $\mathcal{T}$.

\begin{definition}\label{gca}	
		Given an initial generalized quantum seed  $\big(\widetilde{\mathbf{X}},{\bf{h}},\Lambda,\widetilde{B}\big)$, the generalized quantum cluster algebra  $\mathcal{A}\big(\widetilde{\mathbf{X}},{\bf{h}},\Lambda,\widetilde{B}\big)$	is  defined as the $\mathop{\mathbb{ZP}}$-subalgebra of $\mathcal{F}$ generated by all
 generalized quantum cluster variables from the union
of clusters of all generalized quantum seeds obtained from the initial quantum seed by a finite
sequence of mutations.
\end{definition}
Note that, by the Laurent phenomenon \cite{BCDX-2}, the  the generalized quantum cluster algebra  $\mathcal{A}\big(\widetilde{\mathbf{X}},{\bf{h}},\Lambda,\widetilde{B}\big)$ is a $\mathop{\mathbb{ZP}}$-subalgebra of $\mathcal{T}$.

\section{The generalized quantum cluster algebra of type $A^{(2)}_2$}
From now on, we focus on  the generalized quantum cluster algebra associated with the initial generalized quantum seed $(\widetilde{\mathbf{X}},\mathbf{h},\Lambda, \widetilde{B})$, where
$\widetilde{\mathbf{X}}=\mathbf{X}=\{X_{1},X_2\}$, $\mathbf{d}=(2,1)$, $\textbf{h}_1=(1,h,1)$, $\textbf{h}_2=(1,1)$ with
$h\in \mathbb{Z}[v^{\pm 1}]$ and $\overline{h}=h$,
\begin{equation*}
\Lambda=\left(
  \begin{array}{cc}
    0 & 1 \\
    -1 & 0 \\
  \end{array}
\right)
\text{~and~}
\widetilde{B}=\left(
  \begin{array}{cc}
    0 & 1 \\
    -4 & 0 \\
  \end{array}
\right).
\end{equation*}

The quantum torus is $\mathcal{T}=\mathbb{Z}[v^{\pm 1}][X^{\pm 1}_1,X^{\pm 1}_2|X_1X_2=v^2X_2X_1].$ Then the generalized quantum cluster algebras associated with
the initial generalized quantum seed $(\widetilde{\mathbf{X}},\mathbf{h},\Lambda, \widetilde{B})$ is the $\mathbb{Z}[v^{\pm 1}]$-subalgebra of $\mathcal{T}$ generated by the generalized quantum cluster variables $\{X_i~|~i\in\mathbb{Z}\}$, which are obtained from the following exchange relations
\begin{equation*}
X_{k-1}X_{k+1}=\left\{
  \begin{aligned}
    vX_k+1,{\hskip 1cm}&~\text{if}~k~\text{is odd}; \\
    v^4X^4_k+v^{2}hX^2_k+1&,~\text{if}~k~\text{is even}.
  \end{aligned}
  \right.
\end{equation*}

We denote this algebra by $\mathcal A_{v}(1,4)$, which is called  the generalized quantum cluster algebra  of type $A_2^{(2)}$.  An element of $\mathcal A_v(1,4)$ is called to be positive  if it belongs to
$\mathbb{Z}_{\geq 0}[v^{ \pm 1},h][X^{\pm 1}_{1},X^{\pm 1}_{2}]$.

In $\mathcal A_v(1,4)$,  we define a crucial  element  by
 \begin{equation}\label{imaginary}
 Z=v^2X_0^2X_3-(v^2X_1+v+v^{-1})(v^4X_2^2+v^2h).
 \end{equation}
An easy calculation shows that
\begin{equation}\label{eq:imaginary-element}
   Z=X(-1,-2)+X(-1,2)+X(1,-2)
   +(v+v^{-1})X(0,-2)+hX(-1,0),
\end{equation}
from which $Z$ is bar-invariant and positive.

Let $S_r(x)$ be the
$r$-th Chebyshev polynomial of the second kind with $S_0(x)=1$,
$S_1(x)=x$ and
$S_{r+1}(x)=xS_r(x)-S_{r-1}(x)$ for all $r\geq1$. We set $S_r(x)=0$ for
$r<0$.

\section{Cluster multiplication formulas}
We define an algebra automorphism denoted by $\sigma_2$ of $\A_{v}(1,4)$ as follows
$$\sigma_2(X_{i})=X_{i+2}\ \text{~and~} \ \sigma_2(v^{i})=v^{i}\ \ \ (i\in \mathbb{Z}).$$

\begin{lemma}\label{sigma}
In $\A_{v}(1,4)$, we have $\sigma_2(Z)=Z$.
\end{lemma}
\begin{proof}
We prove this identity by direct computation.
Direct multiplication of the Laurent expressions for $X_3$ and $Z$ gives
\begin{equation*}
  \begin{aligned}
  X_3Z
  =&(v^{-2}+v^2h^2+v^6)X(-2,2)+v^2X(-2,6)+v^{-2}X(0,2) +v^2X(-2,-2) \\
  &+v^2X(0,-2) +(1+v^4)h(X(-2,0)+X(-2,4))+h \\
  &+(v+v^3)(X(-1,2)+X(-1,-2)+hX(-1,0))\\
  =&v^{-2}X_2^2+v^2X_4^2+h.
  \end{aligned}
\end{equation*}
Then we have
\begin{align*}
 &\sigma_2(Z)= v^2X^2_2X_5-v^4(v^2X_3+v^{-1}+v)(X^2_4+v^{-2}h) \\
 =& v^6X^2_2X^{-1}_3X^4_4 +v^4hX^2_2X^{-1}_3X^2_4 +v^2X^2_2X_3^{-1} -v^4(v^2X_3+v^{-1}+v) (X_4^2+v^{-2}h) \\
 =& v^2X_3^{-1}X_2^2X_4^4 +hX_3^{-1}X_2^2X_4^2 +v^{-2}X_3^{-1}X_2^2 -v^4(v^2X_3+v^{-1}+v)(X_4^2+v^{-2}h) \\
 =& v^2X_3^{-1}X_2(vX_3+1)X_4^3+hX_3^{-1}X_2(vX_3+1)X_4+v^{-2}X_3^{-1}X_2^2 \\
 &-v^4(v^2X_3+v^{-1}+v)(X_4^2+v^{-2}h) \\
 =& v^2X_3^{-1}(v^3X_3+1)X_2X_4^3+hX_3^{-1}(v^3X_3+1)X_2X_4+v^{-2}X_3^{-1}X_2^2\\
 & -v^4(v^2X_3+v^{-1}+v)(X_4^2+v^{-2}h) \\
 =& v^2(v^3+X_3^{-1})(vX_3+1)X_4^2 +h(v^3+X_3^{-1})(vX_3+1) +v^{-2}X_3^{-1}X_2^2 \\
 &-v^4(v^2X_3+v^{-1}+v)(X_4^2+v^{-2}h) \\
 =& v^2(v^4X_3+v^3+v+X_3^{-1})X_4^2 +h(v^4X_3+v^3+v+X_3^{-1}) +v^{-2}X_3^{-1}X_2^2 \\
 &-v^4(v^2X_3+v^{-1}+v)(X_4^2+v^{-2}h) \\
 =& v^2X_3^{-1}X_4^2+hX_3^{-1}+v^{-2}X_3^{-1}X_2^2=X_3^{-1}(v^{-2}X_2^2+v^2X_4^2+h)=Z.
\end{align*}
The proof is completed.
\end{proof}

\begin{lemma}\label{lem:basic-imaginary}
For  $n\in \mathbb{Z}$, we have
 \begin{equation}\label{eq:basic-imaginary}
  \left\{
  \begin{aligned}
  X_{2n}Z&=v^{-1}X_{2n-2}+vX_{2n+2}, \\
  X_{2n+1}Z&=v^{-2}X_{2n}^2+v^2X_{2n+2}^2+h.
  \end{aligned}
  \right.
\end{equation}
\end{lemma}

\begin{proof}
By the exchange relations, one obtains that $X_0=X(1,-1)+X(0,-1)$ and
$$
X_4=X(-1,3)+hX(-1,1)+X(-1,-1)+X(0,-1).
$$
Note that
\begin{equation*}
  \begin{aligned}
X_1Z=&v^{-2}X(0,-2)+v^2X(0,2)+v^{-2}X(2,-2)+v^{-2}(v^{-1}+v)X(1,-2)+h \\
  =&v^{-2}X_0^2+v^2X_2^2+h
  \end{aligned}
\end{equation*}
and
\begin{equation*}
  \begin{aligned}
X_2Z=&vX(-1,-1)+vX(-1,3)+v^{-1}X(1,-1)+(v^{-1}+v)X(0,-1)+vhX(-1,1) \\
  =&v^{-1}X_0+vX_4,
  \end{aligned}
\end{equation*}

Using the automorphism $\sigma_2$, we obtain that
$$
X_{2n+1}Z=\sigma_{2}^{n}(X_1 Z)=\sigma_{2}^{n}(v^{-2}X_{0}^2+v^2X_{2}^2+h)=v^{-2}X_{2n}^2+v^2X_{2n+2}^2+h
$$
and
$$
X_{2n}Z=\sigma_{2}^{n-1}(X_2 Z)=\sigma_{2}^{n-1}(v^{-1}X_{0}+vX_{4})=v^{-1}X_{2n-2}+vX_{2n+2},
$$
as desired.
\end{proof}

 For $n\geq m\geq1$, it is  easy to see  that
\begin{equation}\label{eq:ss-product}
 S_n(Z)S_m(Z)=\sum_{k=0}^{m}S_{n+m-2k}(Z).
\end{equation}

In the following, empty sums are zero.
\begin{theorem}\label{thm:cluster-multiplication}
In $\mathcal A_v(1,4)$, we have
\begin{enumerate}

\item[(1)] For every $m\in\mathbb Z$ and $n\geq1$,
\begin{align}
 X_{2m+1}S_{2n-1}(Z)
 &=v^{-2}X_{2m}^2S_{2n-2}(Z)
   +(v+v^3)\sum_{k=0}^{n-2}v^{4k}S_{2n-3-2k}(Z)
   +v^{4n-2}X_{2m+2n}^2\notag\\
 &\quad+h\sum_{k=0}^{n-1}v^{4k}S_{2n-2-2k}(Z),
 \label{eq:odd-s-product}
\end{align}
\begin{align}
 X_{2m+1}S_{2n}(Z)
 &=v^{-2}X_{2m}^2 S_{2n-1}(Z)
   +(v+v^3)\sum_{k=0}^{n-1}v^{4k}S_{2n-2-2k}(Z)
   +v^{4n}X_{2m+2n+1}\notag\\
 &\quad+h\sum_{k=0}^{n-1} v^{4k}S_{2n-1-2k}(Z).
 \label{eq:shifted-odd-s-even}
\end{align}

\item[(2)]
For every $m\in\mathbb Z$ and $n\geq1$,
\begin{equation}\label{eq:even-s-product}
 X_{2m} S_n(Z)=v^{-1}X_{2m-2}S_{n-1}(Z)+v^nX_{2m+2n}
           =\sum_{k=0}^n v^{2k-n}X_{2m-2n+4k}.
\end{equation}
\end{enumerate}
\end{theorem}

\begin{proof}
(1) Using the fact that $\sigma_2(Z)=Z$, we know that
$$X_{2m+1}S_{2n-1}(Z)=\sigma_2^m(X_1S_{2n-1}(Z))\ \ \text{and}\ \ X_{2m+1}S_{2n}(Z)=\sigma_2^m(X_1S_{2n}(Z)).$$

It therefore suffices to show that
\begin{align*}
 X_1S_{2n-1}(Z) =& v^{-2}X_0^2S_{2n-2}(Z) +\sum\limits_{k=0}^{n-2}(v^{4k+1}+v^{4k+3})S_{2n-3-2k}(Z) +v^{4n-2}X_{2n}^2 \\
 &+h\sum\limits_{k=0}^{n-1}v^{4k}S_{2n-2-2k}(Z)
\end{align*}
and
 \begin{align*}
 X_1S_{2n}(Z) =& v^{-2}X_0^2S_{2n-1}(Z) +\sum\limits_{k=0}^{n-1}(v^{4k+1}+v^{4k+3})S_{2n-2-2k}(Z) +v^{4n}X_{2n+1} \\
 &+h\sum\limits_{k=0}^{n-1}v^{4k}S_{2n-1-2k}(Z).
\end{align*}
Note that $X_1S_1(Z)=v^{-2}X_0^2+v^2X_2^2+h$, we have
\begin{align*}
 &X_1S_2(Z) = (X_1S_1(Z))S_1(Z)-X_1=(v^{-2}X_0^2+v^2X_2^2+h)S_1(Z)-X_1 \\
 =& v^{-2}X_0^2S_1(Z)+v^2X_2(v^{-1}X_0+vX_4)+hS_1(Z)-X_1 \\
 =& v^{-2}X_0^2S_1(Z) +v(v^{-1}X_1+1) +v^3(vX_3+1) +hS_1(Z) -X_1 \\
 =& v^{-2}X_0^2S_1(Z)+(v+v^3)S_0(Z)+v^4X_3+hS_1(Z)
\end{align*}
and
\begin{align*}
 &X_1S_3(Z) = (X_1S_2(Z))S_1(Z)-X_1S_1(Z) \\
 =& v^{-2}X_0^2S_1(Z)^2+(v+v^3)S_1(Z)+v^4X_3S_1(Z) +hS_1(Z)^2 -X_1S_1(Z) \\
 =& v^{-2}X_0^2(S_2(Z)+1) +(v+v^3)S_1(Z) +v^4(v^{-2}X_2^2+v^2X_4^2+h) +S_1(Z)^2h \\
 &-(v^{-2}X_0^2+v^2X_2^2+h) \\
 =& v^{-2}X_0^2S_2(Z)+(v+v^3)S_1(Z)+v^6X_4^2 +h(S_2(Z)+v^4S_0(Z)).
\end{align*}

Assume that \eqref{eq:odd-s-product} and \eqref{eq:shifted-odd-s-even}
hold for $m=0$ and $n=k$. Then we have
\begin{align*}
 &X_1S_{2k+1}(Z) = X_1S_{2k}(Z)S_1(Z)-X_1S_{2k-1}(Z) \\
 =& v^{-2}X^2_0S_{2k-1}(Z)S_1(Z) +\sum\limits_{l=0}^{k-1}(v^{4l+1}+v^{4l+3})S_{2k-2-2l}(Z)S_1(Z) +v^{4k}X_{2k+1}S_1(Z) \\
 &+h\sum\limits_{l=0}^{k-1}v^{4l}S_{2k-1-2l}(Z)S_1(Z) -v^{-2}X^2_0S_{2k-2}(Z)\\
 &  -\sum\limits_{l=0}^{k-2}(v^{4l+1}+v^{4l+3})S_{2k-3-2l}(Z) -v^{4k-2}X_{2k}^2 -h\sum\limits_{l=0}^{k-1}v^{4l}S_{2k-2-2l}(Z) \\
 =& v^{-2}X^2_0S_{2k}(Z) +\sum\limits_{l=0}^{k-2}(v^{4l+1}+v^{4l+3})S_{2k-1-2l}(Z) +(v^{4k-3}+v^{4k-1})S_1(Z) \\
 & +(v^{4k-2}X_{2k}^2+v^{4k+2}X_{2k+2}^2+v^{4k}h) -v^{4k-2}X_{2k}^2 +h\sum\limits_{l=0}^{k-1}v^{4l}S_{2k-2l}(Z)\displaybreak[1] \\
 =& v^{-2}X^2_0S_{2k}(Z) +\sum\limits_{l=0}^{k-1}(v^{4l+1}+v^{4l+3})S_{2k-1-2l}(Z) +v^{4k+2}X_{2k+2}^2 +h\sum\limits_{l=0}^{k}v^{4l}S_{2k-2l}(Z)
\end{align*}
and
\begin{align*}
 &X_1S_{2k+2}(Z) = X_1S_{2k+1}(Z)S_1(Z)-X_1S_{2k}(Z) \\
 = &v^{-2}X^2_0S_{2k}(Z)S_1(Z) +\sum\limits_{l=0}^{k-1}(v^{4l+1}+v^{4l+3})S_{2k-1-2l}(Z)S_1(Z)+v^{4k+2}X_{2k+2}^2S_1(Z) \\
 &+h\sum\limits_{l=0}^{k}v^{4l}S_{2k-2l}(Z)S_1(Z) -v^{-2}X^2_0S_{2k-1}(Z)\\
 &-\sum\limits_{l=0}^{k-1}(v^{4l+1}+v^{4l+3})S_{2k-2-2l}(Z) -v^{4k}X_{2k+1} -h\sum\limits_{l=0}^{k-1}v^{4l}S_{2k-1-2l}(Z)\displaybreak[1] \\
 =& v^{-2}X^2_0S_{2k+1}(Z) +\sum\limits_{l=0}^{k-1}(v^{4l+1}+v^{4l+3})S_{2k-2l}(Z) +v^{4k+2}X_{2k+2}(v^{-1}X_{2k}+vX_{2k+4}) \\
 & +h\sum\limits_{l=0}^{k}v^{4l}S_{2k+1-2l}(Z) -v^{4k}X_{2k+1}\displaybreak[1] \\
 =& v^{-2}X^2_0S_{2k+1}(Z) +\sum\limits_{l=0}^{k-1}(v^{4l+1}+v^{4l+3})S_{2k-2l}(Z) +v^{4k}X_{2k+1} +v^{4k+4}X_{2k+3}  \\
 & +v^{4k+1} +v^{4k+3} +h\sum\limits_{l=0}^{k}v^{4l}S_{2k+1-2l}(Z) -v^{4k}X_{2k+1} \\
 =& v^{-2}X^2_0S_{2k+1}(Z) +\sum\limits_{l=0}^{k}(v^{4l+1}+v^{4l+3})S_{2k-2l}(Z) +v^{4k+4}X_{2k+3} +h\sum\limits_{l=0}^{k}v^{4l}S_{2k+1-2l}(Z).
\end{align*}
Thus \eqref{eq:odd-s-product} and \eqref{eq:shifted-odd-s-even}
hold for $m=0$, and the general case follows by applying $\sigma_2^m$.

(2) Note that $X_2S_1(Z)=v^{-1}X_0+vX_4$, we have
\begin{align*}
 &X_2S_2(Z) = X_2(S_1(Z)^2-1)=(v^{-1}X_0+vX_4)S_1(Z)-X_2 \\
 =& v^{-1}X_0S_1(Z)+v(v^{-1}X_2+ vX_6)-X_2 = v^{-1}X_0S_1(Z)+v^2X_6
\end{align*}
and
\begin{align*}
 &X_2S_3(Z) = X_2(S_2(Z)S_1(Z)-S_1(Z))=(v^{-1}X_0S_1(Z)+v^2X_6)S_1(Z)-X_2S_1(Z) \\
 =& v^{-1}X_0S_1(Z)^2 +v^2(v^{-1}X_4+vX_8) -(v^{-1}X_0+vX_4)
 = v^{-1}X_0S_2(Z)+v^3X_8.
\end{align*}
When $m=1$, assume that the first equality in \eqref{eq:even-s-product}
holds for both $n=k$ and $n=k-1$ with $k\geq3$. Then
\begin{align*}
 &X_2S_{k+1}(Z) = (X_2S_k(Z))Z-X_2S_{k-1}(Z) \\
 =& v^{-1}X_0\bigl(S_{k-1}(Z)Z-S_{k-2}(Z)\bigr) +v^kX_{2k+2}Z-v^{k-1}X_{2k}= v^{-1}X_0S_k(Z)+v^{k+1}X_{2k+4}.
\end{align*}
Since $\sigma_2(Z)=Z$,
we obtain
\begin{align*}
 X_{2m}S_n(Z) = \sigma_2^{m-1}\bigl(v^{-1}X_0S_{n-1}(Z) +v^nX_{2n+2}\bigr)= v^{-1}X_{2m-2}S_{n-1}(Z)+v^nX_{2m+2n}.
\end{align*}
For the second equality in \eqref{eq:even-s-product}, when $n=1$, it follows from Lemma \ref{lem:basic-imaginary}. If the second equality holds at $n-1$ for every
$m\in\mathbb{Z}$, it follows that
\begin{align*}
 &X_{2m}S_n(Z) =v^{-1}X_{2m-2}S_{n-1}+v^{n}X_{2m+2n} \\
 =& v^{-1}\sum_{k=0}^{n-1}v^{2k-n+1} X_{2(m-1)-2(n-1)+4k}+v^nX_{2m+2n}=\sum_{k=0}^{n}v^{2k-n}X_{2m-2n+4k}.
\end{align*}
The proof is completed.
\end{proof}

\begin{theorem}\label{thm:cluster-variable-products}
In $\mathcal A_v(1,4)$,  we have
\begin{enumerate}
\item[(1)] For  every $m\in\mathbb Z$ and $n\geq2$,
\begin{align*}
  X_{2m+1}X_{2m+2n} =& v^3X_{2m+2}^2X_{2m+2n-2}+v^{4-n}X_{2m+2}S_{n-3}(Z) \\
  & +v^{1-n}X_{2m}S_{n-2}(Z)+v^{3-n}hX_{2m+2}S_{n-2}(Z).
\end{align*}
\item[(2)] For every $m\in\mathbb Z$ and  $n\geq1$,
\begin{align*}
   X_{2m-2n}X_{2m+1} =& v^3X_{2m-2n+2}X_{2m}^2+v^{3-n}S_{n-2}(Z)X_{2m} \\
   &+v^{-n}S_{n-1}(Z)X_{2m+2}+v^{2-n}hS_{n-1}(Z)X_{2m}.
\end{align*}

\item[(3)] For every $m\in\mathbb Z$ and $n\geq1$,
\begin{align*}
 X_{2m+1}X_{2m+2n+1} =& v^4X_{2m+2}^2X_{2m+2n}^2+1+\sum_{k=0}^{n-2}v^{2-2k}X_{2m+2}X_{2m+4+4k} \\
 & +\sum_{k=0}^{n-2}v^{-2-2k}X_{2m}X_{2m+6+4k}+h\sum_{k=0}^{n-1}v^{2-2k}X_{2m+2}X_{2m+2+4k}.
\end{align*}
\item[(4)] For every $m\in\mathbb Z$ and $n\geq2$,
\begin{align*}
 X_{2m}X_{2m+2n} &= v^2X_{2m+2}X_{2m+2n-2}+v^{1-n}S_{n-1}(Z) +v^{3-n}S_{n-3}(Z)+v^{2-n}hS_{n-2}(Z).
\end{align*}
\end{enumerate}
\end{theorem}

\begin{proof}
(1) Since $X_{2m+1}X_{2m+2n}=\sigma_2^m(X_1X_{2n})$, we only need to show that
\begin{align*}
 X_1X_{2n} = v^3X_2^2X_{2n-2} +v^{4-n}X_2S_{n-3}(Z) +v^{1-n}X_0S_{n-2}(Z) +v^{3-n}hX_2S_{n-2}(Z).
\end{align*}

The initial cases are $n=2$ and $n=3$. We have
\begin{align*}
 &X_1X_4 = X_1v^{-1}(X_2S_1(Z)-v^{-1}X_0)= vX_2(v^{-2}X_0^2+v^2X_2^2+h)-v^{-2}X_1X_0 \\
 =& v^{-1}(v^{-1}X_1+1)X_0 +v^3X_2^3+vhX_2 -v^{-2}X_1X_0 = v^3X_2^3 +v^{-1}X_0+vhX_2
\end{align*}
and
\begin{align*}
 &X_1X_6 = X_1v^{-1}(X_4S_1(Z)-v^{-1}X_2)= v^{-1}(v^3X_2^3+v^{-1}X_0+vhX_2)S_1(Z)-v^{-2}X_1X_2 \\
 =& v^2X_2^2(v^{-1}X_0+vX_4) +v^{-2}X_0S_1(Z) +hX_2S_1(Z) -v^{-2}X_1X_2 \\
 =& vX_2(v^{-1}X_1+1) +v^3X_2^2X_4 +v^{-2}X_0S_1(Z) +hX_2S_1(Z) -v^{-2}X_1X_2 \\
 =& v^3X_2^2X_4 +vX_2 +v^{-2}X_0S_1(Z) +hX_2S_1(Z).
\end{align*}

Assume that
\begin{align*}
 X_1X_{2k} &= v^3X_2^2X_{2k-2} +v^{4-k}X_2S_{k-3}(Z) +v^{1-k}X_0S_{k-2}(Z) +v^{3-k}hX_2S_{k-2}(Z), \\
 X_1X_{2k-2} &= v^3X_2^2X_{2k-4} +v^{5-k}X_2S_{k-4}(Z) +v^{2-k}X_0S_{k-3}(Z) +v^{4-k}hX_2S_{k-3}(Z).
\end{align*}
Then, for $k\geq3$, we have
\begin{align*}
 &X_1X_{2k+2} = X_1v^{-1}(X_{2k}S_1(Z)-v^{-1}X_{2k-2}) \\
 =& v^{-1}\bigl(v^3X_2^2X_{2k-2}+v^{4-k}X_2S_{k-3}(Z) +v^{1-k}X_0S_{k-2}(Z)+v^{3-k}hX_2S_{k-2}(Z)\bigr)S_1(Z)\\
 & -v^{-2}X_1X_{2k-2} \\
 =& v^2X_2^2(v^{-1}X_{2k-4}+vX_{2k}) +v^{3-k}X_2(S_{k-2}(Z)+S_{k-4}(Z)) +v^{-k}X_0(S_{k-1}(Z)+S_{k-3}(Z)) \\
 & +v^{2-k}hX_2(S_{k-1}(Z)+S_{k-3}(Z)) \\
 &-\bigl(vX_2^2X_{2k-4} +v^{3-k}X_2S_{k-4}(Z) +v^{-k}X_0S_{k-3}(Z) +v^{2-k}hX_2S_{k-3}(Z)\bigr) \\
 =& v^3X_2^2X_{2k} +v^{3-k}X_2S_{k-2}(Z) +v^{-k}X_0S_{k-1}(Z) +v^{2-k}hX_2S_{k-1}(Z).
\end{align*}

(2) Using the fact that $X_{-2n+2m}X_{2m+1}=\sigma_2^m(X_{-2n}X_1)$, it suffices to prove the equality
\begin{align*}
 X_{-2n}X_1 = v^3X_{-2n+2}X_0^2 +v^{3-n}S_{n-2}(Z)X_0 +v^{-n}S_{n-1}(Z)X_2 +v^{2-n}hS_{n-1}(Z)X_0.
\end{align*}
Note that
\begin{align*}
 &X_{-2}X_1 = v(X_0S_1(Z)-vX_2)X_1= vX_0(v^2X_0^2+v^{-2}X_2^2+h)-v^2X_2X_1 \\
 =& v^3X_0^3+v^{-1}(vX_1+1)X_2+vhX_0-v^2X_2X_1 = v^3X_0^3+v^{-1}X_2 +vhX_0
\end{align*}
and
\begin{align*}
 &X_{-4}X_1 = v^{-1}(S_1(Z)X_{-2}-v^{-1}X_0)X_1= v^{-1}S_1(Z)(v^3X_0^3+v^{-1}X_2 +vhX_0) -v^{-2}X_0X_1 \\
 =& v^2S_1(Z)X_0^3+v^{-2}S_1(Z)X_2+hS_1(Z)X_0 -v^{-2}X_0X_1 \\
 =& v^2(vX_{-2}+v^{-1}X_2)X_0^2+v^{-2}S_1(Z)X_2+hS_1(Z)X_0 -v^{-2}X_0X_1 \\
 =& v^3X_{-2}X_0^2 +v(v^{-1}X_1+1)X_0 +v^{-2}S_1(Z)X_2 +hS_1(Z)X_0 -v^{-2}X_0X_1 \\
 =& v^3X_{-2}X_0^2 +vX_0 +v^{-2}S_1(Z)X_2+hS_1(Z)X_0.
\end{align*}

Assume that
\begin{align*}
 X_{-2k}X_1 &= v^3X_{-2k+2}X_0^2 +v^{3-k}S_{k-2}(Z)X_0 +v^{-k}S_{k-1}(Z)X_2 +v^{2-k}hS_{k-1}(Z)X_0, \\
 X_{-2k+2}X_1 &= v^3X_{-2k+4}X_0^2 +v^{4-k}S_{k-3}(Z)X_0 +v^{1-k}S_{k-2}(Z)X_2 +v^{3-k}hS_{k-2}(Z)X_0
\end{align*}
Then, for $k\geq2$, we have
\begin{align*}
 &X_{-2k-2}X_1 = v^{-1}(S_1(Z)X_{-2k}-v^{-1}X_{-2k+2})X_1 \\
 =& v^{-1}S_1(Z)\bigl(v^3X_{2-2k}X_0^2 +v^{3-k}S_{k-2}(Z)X_0 +v^{-k}S_{k-1}(Z)X_2 +v^{2-k}hS_{k-1}(Z)X_0\bigr)\\
 &-v^{-2}X_{2-2k}X_1 \\
 =& v^2S_1(Z)X_{2-2k}X_0^2 +v^{2-k}S_{k-2}(Z)S_1(Z)X_0 +v^{-k-1}S_{k-1}(Z)S_1(Z)X_2 \\
 &+v^{1-k}hS_{k-1}(Z)S_1(Z)X_0 \\
 & -v^{-2}\bigl(v^3X_{4-2k}X_0^2 +v^{4-k}S_{k-3}(Z)X_0 +v^{1-k}S_{k-2}(Z)X_2 +v^{3-k}hS_{k-2}(Z)X_0\bigr) \\
 =& v^2(vX_{-2k}+v^{-1}X_{4-2k})X_0^2 +v^{2-k}(S_{k-2}(Z)S_1(Z)-S_{k-3}(Z))X_0  -vX_{4-2k}X_0^2\\
 & +v^{-k-1}(S_{k-1}(Z)S_1(Z)-S_{k-2}(Z))X_2 +v^{1-k}h(S_{k-1}(Z)S_1(Z)-S_{k-2}(Z))X_0  \\
 =& v^3X_{-2k}X_0^2 +v^{2-k}S_{k-1}(Z)X_0 +v^{-k-1}S_{k}(Z)X_2 +v^{1-k}hS_{k}(Z)X_0.
\end{align*}

(3)
Since $X_{2m+1}X_{2m+2n+1}=\sigma_2^m(X_1X_{2n+1})$, we need to show that
  \begin{align*}
 X_1X_{2n+1} =& v^4X_2^2X_{2n}^2 +\sum\limits_{k=0}^{n-2}v^{2-2k}X_2X_{4+4k} +\sum\limits_{k=0}^{n-2}v^{-2k-2}X_0X_{6+4k} \\
 &+1 +h\sum\limits_{k=0}^{n-1}v^{2-2k}X_2X_{2+4k}.
\end{align*}
Note that $S_r(Z)X_{2n}=\overline{X_{2n}S_r(Z)}=\overline{\sum_{k=0}^r v^{2k-r}X_{2n-2r+4k}}=\sum_{k=0}^{r}v^{r-2k}X_{2n-2r+4k}$, we have
\begin{align*}
 &X_1X_{2n+1} = X_1v(X_{2n+2}X_{2n}-1) \\
 =& v\bigl(v^3X_2^2X_{2n}
        +v^{3-n}X_2S_{n-2}(Z) +v^{-n}X_0S_{n-1}(Z)
        +v^{2-n}hX_2S_{n-1}(Z)\bigr)X_{2n} -vX_1 \\
 =& v^4X_2^2X_{2n}^2 +v^{4-n}X_2S_{n-2}(Z)X_{2n} +v^{1-n}X_0S_{n-1}(Z)X_{2n} +v^{3-n}hX_2S_{n-1}(Z)X_{2n} -vX_1 \displaybreak[1]\\
 =& v^4X_2^2X_{2n}^2 +v^{4-n}X_2\sum\limits_{k=0}^{n-2}v^{n-2k-2}X_{4+4k} +(v^{1-n}X_0+v^{3-n}hX_2)\sum\limits_{k=0}^{n-1}v^{n-2k-1}X_{2+4k}-vX_1 \displaybreak[1]\\
 =& v^4X_2^2X_{2n}^2 +\sum\limits_{k=0}^{n-2}v^{2-2k}X_2X_{4+4k} +\sum\limits_{k=0}^{n-1}v^{-2k}X_0X_{2+4k} + h\sum\limits_{k=0}^{n-1}v^{2-2k}X_2X_{2+4k} -vX_1 \\
 =& v^4X_2^2X_{2n}^2 +\sum\limits_{k=0}^{n-2}v^{2-2k}X_2X_{4+4k} +\sum\limits_{k=0}^{n-2}v^{-2k-2}X_0X_{6+4k} +1 +h\sum\limits_{k=0}^{n-1}v^{2-2k}X_2X_{2+4k}.
\end{align*}

(4) Since $X_{2m}X_{2m+2n}=\sigma_2^{m-1}(X_2X_{2n+2})$, it suffices to show that
\begin{align*}
 X_2X_{2n+2} = v^2X_4X_{2n} +v^{1-n}S_{n-1}(Z) +v^{3-n}S_{n-3}(Z) +v^{2-n}hS_{n-2}(Z).
\end{align*}
Note that $X_2X_4=vX_3+1$ and $v^2X_4X_2=v^{-1}X_3+1$. Now we compute
\begin{align*}
 &X_2X_6 = X_2v^{-1}(X_4S_1(Z)-v^{-1}X_2)= v^{-1}(vX_3+1)S_1(Z)-v^{-2}X_2^2 \\
 =& X_3S_1(Z)+v^{-1}S_1(Z)-v^{-2}X_2^2 =v^{-2}X_2^2+v^2X_4^2+h+v^{-1}S_1(Z)-v^{-2}X_2^2 \\
 =& v^2X_4^2+v^{-1}S_1(Z) +h.
\end{align*}
Similarly, we have
\begin{align*}
 X_2X_8 &= v^2X_4X_6 +v^{-2}S_2(Z) +1 +v^{-1}hS_1(Z),\\
 X_2X_{10} &=  v^2X_4X_8 +v^{-3}S_3(Z) +v^{-1}S_1(Z) +v^{-2}hS_2(Z),\\
X_2X_{12} & =  v^2X_4X_{10} +v^{-4}S_4(Z) +v^{-2}S_2(Z) +v^{-3}hS_3(Z).
\end{align*}
Assume that
\begin{align*}
 X_2X_{2k+2} &= v^2X_4X_{2k} +v^{1-k}S_{k-1}(Z) +v^{3-k}S_{k-3}(Z) +v^{2-k}hS_{k-2}(Z), \\
 X_2X_{2k} &= v^2X_4X_{2k-2} +v^{2-k}S_{k-2}(Z) +v^{4-k}S_{k-4}(Z) +v^{3-k}hS_{k-3}(Z)
\end{align*}
for $k\geq 5$. Then, we have
\begin{align*}
&X_2X_{2k+4} = X_2v^{-1}(X_{2k+2}S_1(Z)-v^{-1}X_{2k}) \\
 =& v^{-1}(v^2X_4X_{2k}+v^{1-k}S_{k-1}(Z)+v^{3-k}S_{k-3}(Z)+v^{2-k}hS_{k-2}(Z))S_1(Z) -v^{-2}X_2X_{2k} \\
 =& vX_4(v^{-1}X_{2k-2}+vX_{2k+2}) +v^{-k}S_{k-1}(Z)S_1(Z) +v^{2-k}S_{k-3}(Z)S_1(Z)  \\
 & +v^{1-k}hS_{k-2}(Z)S_1(Z) -(X_4X_{2k-2}+v^{-k}S_{k-2}(Z)+v^{2-k}S_{k-4}(Z)+v^{1-k}hS_{k-3}(Z)) \\
 =& v^2X_4X_{2k+2} +v^{-k}S_k(Z) +v^{2-k}S_{k-2}(Z) +v^{1-k}hS_{k-1}(Z).
\end{align*}
The proof is completed.
\end{proof}

By (\ref{imaginary}) and the definition of $S_n(Z)$, we obtain that $S_n(Z)\in \mathbb{Z}[v^{\pm 1}][X_0,X_1,X_2,X_3]$ for all $n\geq 0$. The following result
gives exact expressions for all generalized quantum
cluster variables as  polynomials in $\mathbb{Z}[v^{\pm 1}][X_0,X_1,X_2,X_3]$.
\begin{corollary}
For $n\geq 0$, we have
\begin{equation}\label{equ2n+2}
  X_{2n+2}=v^{-n}X_2S_n(Z)-v^{-n-1}X_0S_{n-1}(Z),
\end{equation}
\begin{equation}\label{equ-2n}
  X_{-2n}=v^nX_0S_n(Z)-v^{n+1}X_2S_{n-1}(Z),
\end{equation}
\begin{equation}\label{equ2n+3}
\begin{aligned}
X_{2n+3}
=&v^{-4n}X_3S_{2n}(Z)-v^{-4n-2}X_2^2S_{2n-1}(Z) \\
&-\sum_{k=0}^{n-1}v^{4(k-n)}
 \Bigl((v+v^3)S_{2n-2-2k}(Z)+hS_{2n-1-2k}(Z)\Bigr),
 \end{aligned}
\end{equation}
\begin{equation}\label{equ1-2n}
\begin{aligned}
X_{1-2n}
=&v^{4n}X_1S_{2n}(Z)-v^{4n+2}X_2^2S_{2n-1}(Z)\\
&-\sum_{k=0}^{n-1}v^{4(n-k)}
 \Bigl((v^{-1}+v^{-3})S_{2n-2-2k}(Z)+hS_{2n-1-2k}(Z)\Bigr).
 \end{aligned}
\end{equation}

\end{corollary}

\begin{proof}
For $n=0$, these equations are trivial since $S_0(Z)=1$, $S_{-1}(Z)=0$. Now we consider  $n\geq 1$.

Taking $m=1$ in \eqref{eq:even-s-product}, we obtain
$X_2S_n(Z)=v^{-1}X_0S_{n-1}(Z)+v^nX_{2n+2}$,
which gives the equality  \eqref{equ2n+2}.

By \eqref{eq:even-s-product}, we have
$$X_0S_n(Z)=\sum_{k=0}^{n}v^{2k-n}X_{-2n+4k}$$
and
$$
vX_2S_{n-1}(Z)=\sum_{k=0}^{n-1}v^{2k-n+2}X_{4-2n+4k}=\sum_{k=1}^{n}v^{2k-n}X_{-2n+4k}.
$$

Subtracting the above two equalities yields
$X_0S_n(Z)-vX_2S_{n-1}(Z)=v^{-n}X_{-2n}$. Thus,
 the equality \eqref{equ-2n} follows.

By \eqref{eq:shifted-odd-s-even}, we have
\begin{align*}
 X_{3}S_{2n}(Z)
 =&v^{-2}X_{2}^2 S_{2n-1}(Z)
   +(v+v^3)\sum_{k=0}^{n-1}v^{4k}S_{2n-2-2k}(Z)
   +v^{4n}X_{2n+3}\notag\\
 &+h\sum_{k=0}^{n-1} v^{4k}S_{2n-1-2k}(Z).
\end{align*}
Thus,
 the equality \eqref{equ2n+3} follows.

By Lemma \ref{lem:basic-imaginary}, we have $X_{2m}Z=v^{-1}X_{2m-2}+vX_{2m+2}$. Then
\begin{align*}
 &v^{-2}X_{2m}^2Z
 =v^{-3}X_{2m}X_{2m-2}+v^{-1}X_{2m}X_{2m+2} \\
   =&v^{-3}(1+v^{-1}X_{2m-1})+v^{-1}(1+vX_{2m+1})
 =v^{-4}X_{2m-1}+X_{2m+1}+v^{-1}+v^{-3}.
\end{align*}
Thus, for $n\geq1$, by Lemma \ref{lem:basic-imaginary}, we have
\begin{align*}
 &X_{2m+1}S_{2n}(Z)-v^2X_{2m+2}^2S_{2n-1}(Z)\\
 =&X_{2m+1}ZS_{2n-1}(Z)-X_{2m+1}S_{2n-2}(Z)-v^2X_{2m+2}^2S_{2n-1}(Z) \\
 =&v^{-2}X_{2m}^2S_{2n-1}(Z)
        -X_{2m+1}S_{2n-2}(Z)+hS_{2n-1}(Z)\\
 =&\bigl(v^{-2}X_{2m}^2Z-X_{2m+1}\bigr)S_{2n-2}(Z)
        -v^{-2}X_{2m}^2S_{2n-3}(Z)+hS_{2n-1}(Z)\\
 =&v^{-4}\bigl(X_{2m-1}S_{2n-2}(Z)
                    -v^2X_{2m}^2S_{2n-3}(Z)\bigr) +(v^{-1}+v^{-3})S_{2n-2}(Z)+hS_{2n-1}(Z)\\
 =&\ldots \\
 =&v^{-4n}X_{2m-2n+1}+\sum_{k=0}^{n-1}v^{-4k}
 \Bigl((v^{-1}+v^{-3})S_{2n-2-2k}(Z)
       +hS_{2n-1-2k}(Z)\Bigr).
\end{align*}
Therefore 
\begin{equation*}
\begin{aligned}
  &X_{1}S_{2n}(Z)-v^2X_{2}^2S_{2n-1}(Z) \\
  =& v^{-4n}X_{1-2n} +\sum_{k=0}^{n-1}v^{-4k}\Bigl((v^{-1}+v^{-3})S_{2n-2-2k}(Z)+hS_{2n-1-2k}(Z)\Bigr),
\end{aligned}
\end{equation*}

which yields the equality \eqref{equ1-2n}.
\end{proof}

The positivity of all generalized quantum cluster variables is established in the following corollary and is treated as a special case in \cite{rupel} by different approaches.
\begin{corollary}\label{cor}
For every $n\in \mathbb{Z}$, we have $X_n\in \mathbb{Z}_{\geq 0}[v^{\pm 1},h][X_1^{\pm 1},X_2^{\pm 1}]$.
\end{corollary}
\begin{proof}
We firstly prove that $S_{n-1}(Z), X_{2n}\in \mathbb{Z}_{\geq 0}[v^{\pm 1},h][X_1^{\pm 1},X_2^{\pm 1}]$ for all $n\geq 1$. A direct calculation shows that the above statement holds for $n=1,2$.
Suppose that when $n\leq k$, the above statement holds. When $n=k+1$, by Theorem \ref{thm:cluster-variable-products}, we have
$$X_2X_{2k+2}=v^2X_4X_{2k}+v^{-k+1}S_{k-1}(Z)+v^{-k+3}S_{k-3}(Z)+v^{-k+2}hS_{k-2}(Z).$$
Thus, we obtain $X_{2k+2}\in \mathbb{Z}_{\geq 0}[v^{\pm 1},h][X_1^{\pm 1},X_2^{\pm 1}]$. By Theorem \ref{thm:cluster-multiplication}, we have
$$X_2S_k=v^{-1}X_0S_{k-1}(Z)+v^{k}X_{2k+2}.$$
Note that $X_0, X_{2k+2}\in\mathbb{Z}_{\geq 0}[v^{\pm 1},h][X_1^{\pm 1},X_2^{\pm 1}]$,  by induction, we get 
$$
S_{k}(Z)\in \mathbb{Z}_{\geq 0}[v^{\pm 1},h][X_1^{\pm 1},X_2^{\pm 1}].
$$

Then, the positivity of $X_{2n+1}$ ($n\geq 1$) follows from the positivity of $X_{2k}$ ($k\geq 0$) and the following formula in Theorem \ref{thm:cluster-variable-products}:
\begin{equation*}
  \begin{aligned}
    X_1X_{2n+1}=& v^4X_2^2X_{2n}^2 +\sum\limits_{k=0}^{n-2}v^{2-2k}X_2X_{4+4k} +\sum\limits_{k=0}^{n-2}v^{-2-2k}X_0X_{6+4k} \\
     &+1 +h\sum\limits_{k=0}^{n-1}v^{2-2k}X_2X_{2+4k}.
  \end{aligned}
\end{equation*}

For $n\geq 1$, by Theorem \ref{thm:cluster-variable-products}, we have
 $$X_{-2n}X_1 = v^{3}X_{-2n+2}X_0^2 +v^{-n+3}S_{n-2}(Z)X_0+v^{-n}S_{n-1}(Z)X_2 +v^{-n+2}hS_{n-1}(Z)X_0.$$
Thus, by induction on $n$, the positivity of $X_{-2n}$ ($n\geq 1$) can be deduced from the positivity of $X_{0}$ and $S_{k}(Z)$ ($k\geq 0$).

Finally,  the positivity of $X_{-2n+3}$ ($n\geq 2$) follows from the positivity of $X_{-2k}$ and $S_{k}(Z)$ ($k\geq 0$), and the following formula in Theorem \ref{thm:cluster-variable-products}:
\begin{equation*}
  \begin{aligned}
    X_{-2n+3}X_{2}=& v^3X_{-2n+4}^2X_{0}+v^{4-n}X_{-2n+4}S_{n-3}(Z)+v^{1-n}X_{-2n+2}S_{n-2}(Z)\\
    &+v^{3-n}hX_{-2n+4}S_{n-2}(Z).
  \end{aligned}
\end{equation*}
 The proof is completed.
\end{proof}

\section*{Use of AI tools declaration}
 ChatGPT was used only for language editing and improving the clarity of the manuscript. All mathematical results, arguments and proofs were developed and verified by the authors.

\end{document}